\documentclass[11pt,letterpaper,reqno]{amsart}
\usepackage[letterpaper,margin=1in]{geometry}
\usepackage[T1]{fontenc}
\usepackage{newtxtext}
\usepackage{amsmath,amssymb,amsthm,mathtools}
\usepackage{newtxmath}
\numberwithin{equation}{section}
\usepackage{bm}
\usepackage{enumitem}
\usepackage{microtype}
\usepackage[colorlinks=true,linkcolor=blue,citecolor=blue,urlcolor=blue]{hyperref}

\theoremstyle{plain}
\newtheorem{theorem}{Theorem}[section]
\theoremstyle{definition}

\theoremstyle{plain}
\newtheorem{proposition}[theorem]{Proposition}
\newtheorem{lemma}[theorem]{Lemma}
\newtheorem{corollary}[theorem]{Corollary}
\theoremstyle{definition}
\newtheorem{remark}[theorem]{Remark}

\newtheorem{example}[theorem]{Example}
\theoremstyle{plain}
\newtheorem{maintheorem}{Theorem}

\DeclareMathOperator{\Scal}{Scal}
\DeclareMathOperator{\ConjRad}{ConjRad}
\DeclareMathOperator{\InjRad}{InjRad}
\DeclareMathOperator{\op}{op}
\DeclareMathOperator{\HS}{HS}
\DeclareMathOperator{\ad}{ad}

\title[Conjugate and injectivity radius estimates]{Conjugate and Injectivity Radius Estimates\\ on Nilpotent Lie Groups}
\author[Y. Yu]{Yuanda Yu}
\address{Capital Normal University}
\email{yuyuanda4@gmail.com}
\date{December 2026}
\newenvironment{acknowledgments}{\par\addvspace{\medskipamount}\noindent\textbf{Acknowledgments.}\enspace\ignorespaces}{\par\addvspace{\medskipamount}}
\begin{document}
\raggedbottom
\begin{abstract}
For connected nonabelian nilpotent Lie groups with left-invariant metrics $g$, we give an explicit upper bound for $\ConjRad\sqrt{-\Scal_g}$ in terms of the lower central series, yielding a bound that grows at most exponentially with the dimension. For simply connected nonabelian nilpotent Lie groups, we prove $\InjRad\sqrt{-\Scal_g}\ge\pi/\sqrt2$. A key step is the estimate $L\|\mu\|\ge2\sqrt2\,\pi$ for every nonconstant geodesic loop of length $L$ on such a group, where $\mu$ denotes the Lie bracket. On any metric Lie group whose Lie exponential map is a global diffeomorphism, every such loop satisfies $L\|\mu\|\ge2\pi$.

For simply connected two-step nilpotent Lie groups, we characterize equality in the upper bound by a spectral condition on the central operators. When the center has even codimension, equality holds precisely for products of a scaled H-type group and Euclidean space. The two radii coincide, and their common normalized value is at least $\sqrt2\,\pi$, with equality precisely for products of a scaled standard three-dimensional Heisenberg group and Euclidean space.

On simply connected three-step nilpotent Lie groups, the radii also coincide and their common normalized value is at least $\pi$. In arbitrary step, we rule out nonconstant geodesic loops on simply connected nonabelian nilpotent Lie groups whose Lie algebras contain an abelian ideal of codimension one. On each such group the radii coincide, and their common normalized value has infimum $\sqrt2\,\pi$ over all left-invariant metrics.
\end{abstract}
\maketitle

\section{Introduction}\label{sec:introduction}
An inner product $\langle\cdot,\cdot\rangle$ on the Lie algebra $\mathfrak n=\operatorname{Lie}(N)$ of a Lie group $N$ extends uniquely by left translation to a left-invariant Riemannian metric $g$ on $N$, and the pair $(N,g)$ is called a metric Lie group. A connected Lie group $N$ is called $s$-step nilpotent if the lower central series $\mathfrak n^1=\mathfrak n$, $\mathfrak n^{i+1}=[\mathfrak n,\mathfrak n^i]$ of $\mathfrak n$ satisfies $\mathfrak n^s\ne0$ and $\mathfrak n^{s+1}=0$.

Identifying $T_eN$ with $\mathfrak n$, we write $\exp^{\mathrm{Lie}}$ for the Lie exponential map and $\exp^{\mathrm{Riem}}=\exp^{\mathrm{Riem}}_e$ for the Riemannian exponential map at the identity. If $N$ is simply connected and nilpotent, $\exp^{\mathrm{Lie}}$ is a global diffeomorphism~\cite[Theorem~3.6.2]{Varadarajan1974}. We use the conjugate and injectivity radii in their usual Riemannian sense (see Section~\ref{sec:radii-prelim}). By left invariance, both can be computed at the identity.

For any metric Lie group $(G,g)$, let $\mu$ denote the Lie bracket on $\mathfrak g=\operatorname{Lie}(G)$. Its squared norm is $\|\mu\|^2:=\sum_{i,j=1}^{\dim G}|[e_i,e_j]|^2$, where the sum runs over ordered pairs in any orthonormal basis of $\mathfrak g$. For a connected nilpotent metric Lie group $(N,g)$, we recall the standard scalar curvature identity (see Lemma~\ref{lem:scalar})
\begin{equation}
 \Scal_g=-\frac14\|\mu\|^2.
\end{equation}
For nonabelian $N$, this identity gives $\Scal_g<0$. We seek an upper bound for the first of the following scale-invariant quantities and, when $N$ is simply connected, a lower bound for the second.
\begin{equation}
 \ConjRad_g(N)\sqrt{-\Scal_g},\qquad
 \InjRad_g(N)\sqrt{-\Scal_g}.
\end{equation}

\subsection{Conjugate radius estimates}\label{sec:intro-conjugate}
Simply connected abelian groups with left-invariant metrics are Euclidean and have infinite conjugate and injectivity radii. By contrast, O'Sullivan~\cite[Theorem~B and Corollary~2]{OSullivan} proved that any left-invariant metric on a connected nonabelian nilpotent group has conjugate points. Thus $\exp^{\mathrm{Riem}}_e$ has critical points even when $N$ is simply connected and $\exp^{\mathrm{Lie}}$ is everywhere regular. Naitoh--Sakane~\cite[Theorem~2.1]{NaitohSakane1981} further showed that the first conjugate locus of the identity in a connected nonabelian nilpotent group intersects the center.

To estimate the conjugate radius, one might look along geodesics from the identity with central initial velocity. In the four-dimensional three-step family of Example~\ref{ex:normalized-four-dimensional}, however, the first conjugate times along all such unit-speed geodesics tend to infinity even though $\|\mu\|=1$.

We obtain an explicit upper bound for the normalized conjugate radius in terms of the dimensions of the layers of the lower central series and the codimensions of the centers of the corresponding quotients.
\begin{maintheorem}\label{thm:main-a}
Let $(N,g)$ be a connected nonabelian nilpotent Lie group of dimension $n$ with a left-invariant Riemannian metric. Let $\mathfrak n^i$ denote the lower central series of its Lie algebra $\mathfrak n$, and let $s$ be its nilpotency step. For $1\le i\le s$, write $\mathfrak g_i=\mathfrak n/\mathfrak n^{i+1}$ and $d_i=\dim(\mathfrak n^i/\mathfrak n^{i+1})$. Define
\begin{equation}\label{eq:effective-dimensions}
 q_i^{\mathrm{eff}}=\dim\mathfrak g_i-\dim Z(\mathfrak g_i),
 \qquad 1\le i\le s.
\end{equation}
For $2\le i\le s$, set $h_i=2d_i\lfloor q_i^{\mathrm{eff}}/2\rfloor$ and $m_i=2\min\{d_i,2\}$. Then
\begin{equation}\label{eq:layered-main}
 \ConjRad_g(N)\sqrt{-\Scal_g}
 \le\pi\left(\sum_{i=2}^s h_i\prod_{j=i+1}^s(1+m_j)\right)^{1/2},
\end{equation}
where an empty product equals $1$.
\end{maintheorem}

\begin{remark}
We prove Theorem~\ref{thm:main-a} on the universal Riemannian cover of $N$.

In each fixed dimension, O'Sullivan's theorem, compactness of the space of unit-norm nilpotent brackets, and stability of negative index forms also give a uniform upper bound for the normalized conjugate radius. This argument gives no explicit constant (see Appendix~\ref{sec:qualitative-appendix}).
\end{remark}

Theorem~\ref{thm:main-a} also yields a bound depending only on the dimension.
\begin{corollary}\label{cor:dimension-bound}
Let $(N,g)$ be a connected nonabelian nilpotent Lie group of dimension $n$ with a left-invariant Riemannian metric. Then
\begin{equation}\label{eq:Cn}
 \ConjRad_g(N)\sqrt{-\Scal_g}
 \le\widetilde C_n:=\pi\left(2\sum_{r=2}^{n-1}\left\lfloor\frac r2\right\rfloor 3^{n-1-r}\right)^{1/2}
 \le\pi\sqrt{\frac{27}{8}}\,3^{(n-3)/2}.
\end{equation}
In particular, $\widetilde C_3=\sqrt2\,\pi$, $\widetilde C_4=2\sqrt2\,\pi$, and $\widetilde C_5=2\sqrt7\,\pi$.
\end{corollary}

\subsection{Geodesic loops and injectivity radius estimates}\label{sec:intro-loops}
We next turn to lower bounds for the injectivity radius. A natural motivation comes from the theory of almost flat manifolds.

Let $M=\Gamma\backslash N$ be a compact nilmanifold, where $N$ is a simply connected nilpotent Lie group and $\Gamma$ is a cocompact lattice. It is well known that for every $\varepsilon>0$, $M$ admits an $\varepsilon$-almost flat metric $h$ induced by a left-invariant metric on $N$. Here $\varepsilon$-almost flat means that $|K_h|\operatorname{diam}_h(M)^2<\varepsilon$, where $|K_h|$ denotes the supremum of the absolute sectional curvature (see~\cite[Example~1.2(b)]{Gromov1978AlmostFlat} and~\cite[Proposition~7.7.2]{BuserKarcher1981}). Conversely, the Gromov--Ruh almost flat theorem asserts that every closed $\varepsilon$-almost flat $n$-manifold is diffeomorphic to an infranilmanifold for sufficiently small $\varepsilon$ depending only on $n$~\cite{Gromov1978AlmostFlat,Ruh1982AlmostFlat}.

Although the injectivity radius of a closed almost flat manifold can be arbitrarily small, its Riemannian universal cover admits a uniform lower bound after curvature normalization. More precisely, there exist $\varepsilon(n),\delta(n)>0$ such that if a closed Riemannian manifold $(M^n,h)$ satisfies $|K_h|\le1$ and $\operatorname{diam}_h(M)\le\varepsilon(n)$, then its Riemannian universal cover $(\widetilde M,\widetilde h)$ satisfies
\begin{equation}\label{eq:almost-flat-cover}
 \InjRad_{\widetilde h}(\widetilde M)\ge\delta(n)
\end{equation}
(see~\cite[Section~5.2.2]{BuserKarcher1981} and~\cite[Theorem~3\textup{(3.2)}]{Rong2022AlmostFlat}).

In particular, this estimate applies to certain left-invariant metrics on simply connected nilpotent Lie groups admitting cocompact lattices. In Theorem~\ref{thm:main-c}, we obtain an explicit, dimension-independent lower bound for $\InjRad_g(N)\sqrt{-\Scal_g}$ for every left-invariant metric $g$ on any simply connected nonabelian nilpotent Lie group $N$, without any lattice assumption.

To this end, we first bound the length of nonconstant geodesic loops on Lie groups whose Lie exponential map is a global diffeomorphism. Such groups are simply connected and solvable~\cite[Section~4]{DjokovicHofmann1997}.

\begin{maintheorem}\label{thm:main-b}
Let $(G,g)$ be a connected Lie group with a left-invariant Riemannian metric and nonzero Lie bracket $\mu$ on $\mathfrak g=T_eG$. Suppose that the Lie exponential map is a global diffeomorphism. Then any nonconstant geodesic loop has length $L$ satisfying
\begin{equation}\label{eq:loop-general}
 L\|\mu\|\ge 2\pi.
\end{equation}
If $\mathfrak g$ is nilpotent, then
\begin{equation}\label{eq:loop-nilpotent}
 L\|\mu\|\ge 2\sqrt2\,\pi.
\end{equation}
\end{maintheorem}

\begin{remark}\label{rem:loops-by-step}
It is elementary that every geodesic loop on a homogeneous Riemannian manifold is a closed geodesic (see Section~\ref{sec:radii-prelim}).

Naitoh and Sakane~\cite[Corollary~3.3]{NaitohSakane1981} ruled out nonconstant closed geodesics on simply connected two-step nilpotent metric Lie groups. In contrast, Wheeler~\cite[Theorem~1]{Wheeler2026} constructed a six-dimensional simply connected four-step example with a nonconstant closed geodesic.
\end{remark}

Rauch comparison and Klingenberg's lemma turn the loop estimate into a uniform lower bound.
\begin{maintheorem}\label{thm:main-c}
Let $(N,g)$ be a simply connected nonabelian nilpotent Lie group with a left-invariant Riemannian metric. Then
\begin{equation}\label{eq:inj-general}
 \InjRad_g(N)\sqrt{-\Scal_g}\ge\frac{\pi}{\sqrt2}.
\end{equation}
\end{maintheorem}

Together, Theorem~\ref{thm:main-c} and Corollary~\ref{cor:dimension-bound} show that in each fixed dimension both radii are comparable to $\|\mu\|^{-1}$. Indeed, for every simply connected nonabelian nilpotent metric Lie group of dimension $n$,
\begin{equation}\label{eq:intro-scale-comparison}
 \frac{\sqrt2\,\pi}{\|\mu\|}
 \le\InjRad_g(N)
 \le\ConjRad_g(N)
 \le\frac{2\widetilde C_n}{\|\mu\|}.
\end{equation}

In step three, the loop length estimate in Lemma~\ref{lem:three-step-loop} and Klingenberg's lemma imply that the two radii coincide.

\begin{corollary}\label{cor:three-step}
Let $(N,g)$ be a simply connected three-step nilpotent Lie group with a left-invariant Riemannian metric. Then
\begin{equation}\label{eq:three-step-radii}
 \InjRad_g(N)=\ConjRad_g(N),\qquad
 \InjRad_g(N)\sqrt{-\Scal_g}\ge\pi.
\end{equation}
\end{corollary}

The next proposition gives a sharp radius estimate valid in every nilpotency step.

\begin{proposition}\label{prop:almost-abelian}
Let $N$ be a simply connected nonabelian nilpotent Lie group whose Lie algebra has an abelian ideal of codimension one. For every left-invariant Riemannian metric $g$ there are no nonconstant geodesic loops, and
\begin{equation}\label{eq:almost-abelian-radii}
 \InjRad_g(N)=\ConjRad_g(N),\qquad
 \InjRad_g(N)\sqrt{-\Scal_g}\ge\sqrt2\,\pi.
\end{equation}
For each fixed $N$ in this class, the infimum of either normalized radius over all left-invariant metrics is $\sqrt2\,\pi$.
\end{proposition}

\subsection{Two-step estimates and rigidity}\label{sec:intro-two-step}
On simply connected two-step nilpotent Lie groups, the absence of geodesic loops (Remark~\ref{rem:loops-by-step}) and Klingenberg's lemma imply that the two radii coincide. The central operators determine their common value.

Let $N$ be such a group with a left-invariant metric. Each unit vector $z\in[\mathfrak n,\mathfrak n]$ generates a central geodesic $\gamma_z(t)=\exp^{\mathrm{Lie}}(tz)$. For any central $z$, define the skew-adjoint operator $J_z$ by $\langle J_z X,Y\rangle=\langle z,[X,Y]\rangle$. Eberlein~\cite[Proposition~4.1]{Eberlein} determined the conjugate times along $\gamma_z$ from the spectrum of $J_z$. For unit $z$ in the derived algebra the first such time is $2\pi/\|J_z\|_{\op}$. Gornet and Mast~\cite[Theorem~2.9]{GornetMast2003} proved that a unit-speed geodesic whose initial velocity has central component $z_0$ minimizes up to time $2\pi/\|J_{z_0}\|_{\op}$, interpreted as $+\infty$ if $J_{z_0}=0$.

For simply connected two-step groups with one-dimensional center, Walschap~\cite[Lemma~2.5 and Theorem~2.8]{Walschap1997} determined the first conjugate and cut times along arbitrary unit-speed geodesics, and Jang--Park~\cite[Theorem~2]{JangPark2000} described all their conjugate times.

The equality case of the two-step upper bound involves groups of Heisenberg type (H-type). A nonabelian two-step metric Lie algebra with center $\mathfrak z$ is of H-type if $J_z^2=-|z|^2I$ on $\mathfrak z^\perp$ for every $z\in\mathfrak z$. An isomorphism of metric Lie groups is a Lie group isomorphism that is also a Riemannian isometry.

\begin{samepage}
\begin{maintheorem}\label{prop:two-step-bound}
Let $(N,g)$ be a connected nonabelian two-step nilpotent Lie group of dimension $n$ with a left-invariant Riemannian metric. Write $p=\dim[\mathfrak n,\mathfrak n]$ and $q=\dim\mathfrak n-\dim Z(\mathfrak n)$. Then
\begin{equation}\label{eq:2step}
 \ConjRad_g(N)\sqrt{-\Scal_g}
 \le\pi\sqrt{2p\left\lfloor\frac q2\right\rfloor}
 \le\frac{\pi n}{2}.
\end{equation}
If $q$ is even, equality in the first inequality holds if and only if the universal Riemannian cover of $N$ is isomorphic as a metric Lie group to
\begin{equation}\label{eq:two-step-upper-h-type-rigidity}
 (N_{\mathrm{ht}},c^2g_{\mathrm{ht}})\times\mathbb R^{n-p-q},
\end{equation}
for some $c>0$, where $(N_{\mathrm{ht}},g_{\mathrm{ht}})$ is a simply connected H-type group with its canonical normalized metric, center dimension $p$, and horizontal dimension $q$.
\end{maintheorem}
\end{samepage}

The first inequality in~\eqref{eq:2step} is Theorem~\ref{thm:main-a} for $s=2$. Remark~\ref{rem:odd-codimension} characterizes equality for all $q$ via the spectra of $J_z$.

\begin{corollary}\label{cor:two-step-sharp-injectivity}
Let $(N^n,g)$ be a simply connected nonabelian two-step nilpotent Lie group with a left-invariant Riemannian metric. Put $\lambda_*=\max\{\|J_z\|_{\op}:z\in Z(\mathfrak n),\ |z|=1\}$. Then
\begin{equation}\label{eq:two-step-exact}
 \InjRad_g(N)=\ConjRad_g(N)=\frac{2\pi}{\lambda_*},
\end{equation}
and
\begin{equation}
 \InjRad_g(N)\sqrt{-\Scal_g}\ge\sqrt2\,\pi.
\end{equation}
Equality in this lower bound holds if and only if $(N,g)$ is isomorphic as a metric Lie group to
\begin{equation}\label{eq:two-step-lower-rigidity}
 (H^3,c^2g_H)\times\mathbb R^{n-3},
\end{equation}
for some $c>0$, where $g_H$ is the standard three-dimensional Heisenberg metric.
\end{corollary}

Formula~\eqref{eq:two-step-exact} follows from Gornet and Mast's injectivity radius bound~\cite[Corollary~2.11]{GornetMast2003} and Eberlein's formula for conjugate times along central geodesics~\cite[Proposition~4.1]{Eberlein}.

\begin{remark}\label{rem:tatsuno-comparison}
Equality in the lower bound of Corollary~\ref{cor:two-step-sharp-injectivity} holds precisely when $K_{\max}$ reaches its upper bound $\|\mu\|^2/8$. Tatsuno~\cite[Theorem~D\textup{(1)} and Remark~1.8]{Tatsuno2026} characterizes the same Heisenberg product~\eqref{eq:two-step-lower-rigidity} by $K_{\min}$ attaining its lower bound $-3\|\mu\|^2/8$.
\end{remark}

\subsection{Outline of the proof}\label{sec:intro-proof}
For Theorem~\ref{thm:main-a} we pass to the universal cover, still denoted by $N$. The central operators on each quotient govern both the construction of test fields and the error in lifting them.

Equip $G_i=N/\exp^{\mathrm{Lie}}(\mathfrak n^{i+1})$ with the quotient metric. The lower central series gives the tower
\begin{equation}\label{eq:intro-central-tower}
 N=G_s\longrightarrow\cdots\longrightarrow G_2\longrightarrow G_1.
\end{equation}
Here $G_1$ is abelian, and each arrow is a Riemannian submersion with a closed connected central kernel.

For each $2\le i\le s$ and $T>0$, we construct two nonzero, pointwise orthogonal normal fields of equal length along a unit-speed geodesic in the central kernel of $G_i\to G_{i-1}$, both vanishing at $0$ and $T$. Horizontal lifting through the quotient tower preserves these properties and gives fields $V_{i,1},V_{i,2}$ along a unit-speed geodesic $\gamma_i$ in $N$. O'Neill's curvature formula~\cite{ONeill1966} controls the lifting errors (Lemma~\ref{lem:horizontal-index}) and yields
\begin{equation}\label{eq:intro-lifted-index}
 \frac12\sum_{\ell=1}^2
 \frac{I_{\gamma_i}(V_{i,\ell},V_{i,\ell})}{\int_0^T|V_{i,\ell}|^2\,dt}
 \le\frac{\pi^2}{T^2}-\frac{\Delta_i}{4},
 \qquad 2\le i\le s.
\end{equation}
Let $\lambda_i$ be the largest $\|J_z\|_{\op}$ over unit vectors in the Lie algebra of the kernel at layer $i$. The initial curvature term is $\lambda_i^2/4$. At layer $j>i$, the vertical bracket with the velocity on the test plane has rank $\le\min\{d_j,2\}$. Thus $\Delta_i=\lambda_i^2-\sum_{j>i}m_j\lambda_j^2$ accounts for all lifting errors. A backward recursion bounds $\|\mu\|^2$ in terms of $\max_i\Delta_i$ in~\eqref{eq:layer-weighted-identity}. At a maximizing layer the Morse index theorem gives~\eqref{eq:layered-main}.

For Theorem~\ref{thm:main-b}, the left-trivialized velocity $u$ of a geodesic loop is a nonconstant periodic solution of the Euler--Arnold equation. Differentiating the equation bounds $|u''|$ in terms of $|u'|$. Applying the periodic Wirtinger inequality to $u'$ gives a lower bound on the period. Nilpotency improves the estimate for the symmetric part of each adjoint operator.

Rauch comparison and Klingenberg's lemma then give Theorem~\ref{thm:main-c}. In step three, a variation by dilations in exponential coordinates bounds the length of any loop in terms of the conjugate radius. For almost abelian groups, varying only the component in the abelian ideal rules out loops altogether.

In step two, the equality cases in Theorem~\ref{prop:two-step-bound} and Corollary~\ref{cor:two-step-sharp-injectivity} follow by comparing the largest central frequency with the bracket norm.

Section~\ref{sec:quantitative} gives the preliminaries. Sections~\ref{sec:general}--\ref{sec:two-step} prove the estimates and rigidity statements. Appendix~\ref{sec:qualitative-appendix} presents the compactness argument.
\begin{acknowledgments}
The author thanks Associate Professor Jie Zhou and Professor Shicheng Xu, the author's advisor, for helpful discussions and suggestions. The author is also grateful to Professor Xu and Professor Xiaochun Rong for their advice on the organization of the paper.
\end{acknowledgments}

\noindent\textbf{Use of artificial intelligence.}\enspace The author used ChatGPT to generate mathematical statements and proofs and to refine estimates. The author reviewed the manuscript and takes full responsibility for its contents.\par

\section{Preliminaries}\label{sec:quantitative}
We use the convention $R(X,Y)Z=\nabla_X\nabla_YZ-\nabla_Y\nabla_XZ-\nabla_{[X,Y]}Z$, so that the Jacobi equation is $\nabla_{\dot\gamma}^2J+R(J,\dot\gamma)\dot\gamma=0$. We write $K_g(\sigma)$ for the sectional curvature of a two-plane $\sigma$ and $K_g(X\wedge Y)$ when $X,Y$ form an orthonormal basis of $\sigma$. For left-invariant metrics, $K_{\min}$ and $K_{\max}$ denote the minimum and maximum over two-planes at the identity.

\subsection{Conjugate radius, injectivity radius, and geodesic loops}\label{sec:radii-prelim}
Let $(M,g)$ be a connected complete Riemannian manifold. The conjugate radius at $p$ is the infimum of positive conjugate times along unit-speed geodesics starting at $p$, with $\inf\varnothing=+\infty$. The injectivity radius at $p$ is the supremum of $r>0$ for which $\exp_p^{\mathrm{Riem}}$ restricts to a diffeomorphism on the open ball $B_{g_p}(0,r)\subset T_pM$.
The global radii are the infima of the pointwise radii over $M$. The definitions imply
\begin{equation}\label{eq:radius-order}
 \InjRad_{g,p}(M)\le\ConjRad_{g,p}(M),
 \qquad \InjRad_g(M)\le\ConjRad_g(M).
\end{equation}
A left-invariant Riemannian metric on a connected Lie group is complete, and both radii are constant across the group. Rescaling $g$ to $a^2g$, with $a>0$, multiplies lengths by $a$, so
\begin{equation}\label{eq:metric-scaling-radii}
 \InjRad_{a^2g}(M)=a\InjRad_g(M),\qquad
 \ConjRad_{a^2g}(M)=a\ConjRad_g(M).
\end{equation}
The same scaling laws hold for the pointwise radii.

Riemannian coverings preserve the Jacobi equation and conjugate radii, but need not preserve injectivity radii.

Throughout the paper, injectivity radius refers to the Riemannian exponential map. The Lie injectivity radius is defined using the Lie exponential map and is infinite for simply connected nilpotent groups~\cite[Definition~6.7 and Lemma~6.19]{Lauret2012Convergence}.

A geodesic loop is a nonconstant geodesic segment returning to its initial point. The definition imposes no condition on its endpoint velocities. In the length estimates, loops are parametrized by arc length.

On a homogeneous Riemannian manifold, the endpoint velocities automatically agree. Indeed, let $X$ be a Killing field and $\gamma:[0,L]\to M$ a geodesic loop based at $p$. The Killing equation gives $\langle\nabla_{\dot\gamma}X,\dot\gamma\rangle=0$, so the geodesic equation implies
\begin{equation}\label{eq:killing-geodesic-conservation}
 \frac{d}{dt}\langle\dot\gamma,X\rangle
 =\langle\nabla_{\dot\gamma}\dot\gamma,X\rangle
  +\langle\dot\gamma,\nabla_{\dot\gamma}X\rangle=0.
\end{equation}
Since $\gamma(0)=\gamma(L)=p$, we have $\langle\dot\gamma(L)-\dot\gamma(0),X(p)\rangle=0$. The values of Killing fields span $T_pM$, so the endpoint velocities agree. Uniqueness of the geodesic equation then makes $\gamma$ a closed geodesic.

We use the pointwise form of Klingenberg's lemma~\cite[Lemma~5.7.12]{Petersen2016}. On a complete Riemannian manifold, if the injectivity radius at $p$ is strictly less than the conjugate radius at $p$, there is a geodesic loop based at $p$ of length $2\InjRad_{g,p}(M)$. Indeed, a nearest cut point cannot be conjugate along a minimizing segment in this case, so two minimizing segments join smoothly there.

\subsection{Operator norms and skew-adjoint operators}
For a linear operator $A$ on a finite-dimensional inner product space, write $\|A\|_{\op}=\sup_{|x|=1}|Ax|$ and $\|A\|_{\HS}^2=\operatorname{tr}(A^*A)$, where $A^*$ is the adjoint. Then
\begin{equation}\label{eq:operator-norm-comparison}
 \|A\|_{\op}\le\|A\|_{\HS}
 \le\sqrt{\operatorname{rank}A}\,\|A\|_{\op}.
\end{equation}
For skew-adjoint $J$, the identity $-J^2=J^*J$ gives $\lambda_{\max}(-J^2)=\|J\|_{\op}^2$ and $\operatorname{tr}(-J^2)=\|J\|_{\HS}^2$.
\begin{lemma}\label{lem:skew-max-plane}
Let $E$ be a finite-dimensional real inner product space of dimension at least two, let $J:E\to E$ be skew-adjoint, and put $\lambda=\|J\|_{\op}$. Then there is a two-dimensional $J$-invariant real subspace $P$ such that
\begin{equation}\label{eq:skew-max-plane}
 (-J^2)|_P=\lambda^2 I_P.
\end{equation}
\end{lemma}
\begin{proof}
If $J=0$, the conclusion holds for any two-dimensional subspace. Otherwise, choose a unit vector $u$ with $-J^2u=\lambda^2u$ and set $v=Ju/\lambda$. Skew-adjointness gives $|v|=1$, $\langle u,v\rangle=0$, $Ju=\lambda v$, and $Jv=-\lambda u$. Hence $P=\operatorname{span}\{u,v\}$ has the required property.
\end{proof}

\subsection{Central operators and central geodesics}\label{sec:central-operators}
Let $G$ be a finite-dimensional real Lie group with a left-invariant Riemannian metric $g$, and equip $\mathfrak g=T_eG$ with $g_e$. Write $\mathfrak z=Z(\mathfrak g)$ and $\mathfrak v=\mathfrak z^\perp$. For $z\in\mathfrak z$, define $J_z:\mathfrak g\to\mathfrak g$ by
\begin{equation}
 \langle J_zx,y\rangle=\langle z,[x,y]\rangle,
 \qquad x,y\in\mathfrak g.
\end{equation}
The map $z\mapsto J_z$ is linear, and each $J_z$ is skew-adjoint, annihilates $\mathfrak z$, and preserves $\mathfrak v$. Extend $z$ and $J_z$ by left translation. For left-invariant $X$, the Koszul formula gives
\begin{equation}\label{eq:central-connection-curvature}
 \nabla_Xz=\nabla_zX=-\frac12J_zX,
 \qquad R(X,z)z=-\frac14J_z^2X.
\end{equation}
For $|z|=1$, the curve $\gamma_z(t)=\exp^{\mathrm{Lie}}(tz)$ is a unit-speed geodesic. These identities require neither nilpotency nor simple connectivity.

For central left-invariant fields $U,V$, the identity $J_VU=0$ and~\eqref{eq:central-connection-curvature} give $\nabla_UV=0$. Thus every closed connected central subgroup, equipped with the induced metric, is flat and totally geodesic.

\subsection{Curvature bounds}
For every metric Lie algebra, bracket norms use ordered pairs in an orthonormal basis.

\begin{lemma}\label{lem:scalar}
Let $(N,g)$ be a finite-dimensional connected nilpotent Lie group with a left-invariant Riemannian metric and Lie bracket $\mu$. Then
\begin{equation}\label{eq:scalar}
\Scal_g=-\frac14\|\mu\|^2.
\end{equation}
In particular, $\Scal_g\le0$, with equality if and only if $N$ is abelian.
\end{lemma}
\begin{proof}
The trace of the nilpotent Ricci formula~\cite[equation~(8)]{Lauret} is $\Scal_g=-\|\mu\|^2/2+\|\mu\|^2/4=-\|\mu\|^2/4$. Since $N$ is connected, equality holds precisely when $N$ is abelian.
\end{proof}

\begin{lemma}\label{lem:curv-der}
Let $G$ be a finite-dimensional real Lie group with a left-invariant Riemannian metric $g$ and metric bracket $\mu$. Set $\Lambda=\|\mu\|$. For every $p\in G$ and two-dimensional subspace $\sigma\subset T_pG$,
\begin{equation}
 -\frac{11}{8}\Lambda^2\le K_g(\sigma)\le\frac14\Lambda^2.
\end{equation}
\end{lemma}

\begin{proof}
Put $\kappa=\Lambda/\sqrt2$. Extend a unit vector $X=e_1$ to an orthonormal basis. Since $\Lambda^2\ge2\sum_j|[e_1,e_j]|^2$, homogeneity in $X$ gives
\begin{equation}\label{eq:ad-half}
 \|\ad_X\|_{\op}\le\|\ad_X\|_{\HS}\le\kappa|X|.
\end{equation}
For left-invariant fields, the Koszul formula gives
\begin{equation}\label{eq:left-invariant-connection}
 \nabla_XY=\frac12\bigl([X,Y]-\ad_X^*Y-\ad_Y^*X\bigr),
\end{equation}
where $\ad_X^*$ is the inner product adjoint. For orthonormal $X,Y$, put $B=[X,Y]$ and $U(X,Y)=-\frac12(\ad_X^*Y+\ad_Y^*X)$. Substitution into the curvature definition yields
\begin{equation}\label{eq:sectional-refined}
\begin{aligned}
 K_g(X\wedge Y)
 &=|U(X,Y)|^2-\langle U(X,X),U(Y,Y)\rangle-\frac34|B|^2\\
 &\quad-\frac12\langle[X,B],Y\rangle
       +\frac12\langle[Y,B],X\rangle.
\end{aligned}
\end{equation}
Put $a=\ad_X^*Y$, $b=\ad_Y^*X$, $c=\ad_X^*X$, and $d=\ad_Y^*Y$. The last two terms in~\eqref{eq:sectional-refined} sum to $\langle B,b-a\rangle/2$. Completing squares gives
\begin{equation}\label{eq:sectional-upper-refined}
\begin{aligned}
 K_g(X\wedge Y)
 &=\tfrac12\bigl(|a|^2+|b|^2+|c|^2+|d|^2-|B|^2\bigr)\\
 &\quad-\tfrac14|b-a-B|^2-\tfrac12|c+d|^2.
\end{aligned}
\end{equation}
Complete $X,Y$ to an orthonormal basis $e_1,\ldots,e_n$ with $e_1=X$ and $e_2=Y$. The four squared norms are the contributions of $X,Y$ to the squared Hilbert--Schmidt norms of $\ad_X^*$ and $\ad_Y^*$. Hence
\begin{equation}\label{eq:adjoint-count}
 \begin{aligned}
 |a|^2+|b|^2+|c|^2+|d|^2
 &\le\|\ad_X\|_{\HS}^2+\|\ad_Y\|_{\HS}^2\\
 &=\tfrac12\Lambda^2+|B|^2-\sum_{3\le i<j\le n}|[e_i,e_j]|^2.
 \end{aligned}
\end{equation}
Indeed, the sum of the two squared Hilbert--Schmidt norms counts $[X,Y]$ twice and every other unordered bracket involving $X$ or $Y$ once. Substituting into~\eqref{eq:sectional-upper-refined} gives the upper bound.

For the lower bound,~\eqref{eq:ad-half} gives $|B|,|c|,|d|\le\kappa$ and $|\langle B,b-a\rangle|/2\le\kappa|B|$. Dropping $|U(X,Y)|^2$ in~\eqref{eq:sectional-refined} gives $K_g(X\wedge Y)\ge-\kappa^2-\kappa|B|-3|B|^2/4\ge-11\Lambda^2/8$. Left translations give both bounds at every point.
\end{proof}

\section{Conjugate radius estimates}\label{sec:general}
We prove Theorem~\ref{thm:main-a} by lifting orthogonal pairs of central test fields and selecting a layer of the lower central series. All metrics in this section are left-invariant.

For a unit-speed geodesic $\gamma:[0,T]\to(M,h)$ with $T>0$, let $\mathcal V_0(\gamma)$ be the continuous, piecewise smooth fields vanishing at both endpoints. Their index form is
\begin{equation}
 I(V,W):=\int_0^T\left(
 \langle\nabla_{\dot\gamma}V,\nabla_{\dot\gamma}W\rangle
 -\langle R(V,\dot\gamma)\dot\gamma,W\rangle
 \right)\,dt.
\end{equation}
The Morse index is the maximal dimension of a subspace on which $I$ is negative definite. The index quotient of a nonzero field $V$ is $I(V,V)/\int_0^T|V|^2\,dt$. We use the following consequence of the Morse index theorem~\cite[Theorem~15.1]{MilnorMorse}.
\begin{theorem}\label{thm:negative-index-criterion}
If $I(V,V)<0$ for some $V\in\mathcal V_0(\gamma)$, then $\gamma$ has a conjugate time in $(0,T)$.
\end{theorem}

\subsection{Central geodesics and test fields}\label{sec:central-test}
\begin{lemma}\label{lem:central-test}
Let $(G,g)$ be a metric Lie group, $z\in Z(\mathfrak g)$ a unit vector, and $J_z$ its central operator. Suppose $\lambda>0$ and $J_z^2|_P=-\lambda^2I_P$ on a two-dimensional $J_z$-invariant subspace $P$. For every $T>0$, the unit-speed geodesic $\gamma_z(t)=\exp^{\mathrm{Lie}}(tz)$ admits a smooth nonzero normal field $V$ on $[0,T]$, vanishing at both endpoints, such that
\begin{equation}\label{eq:central-margin}
\frac{I_{\gamma_z,[0,T]}(V,V)}{\int_0^T|V|^2\,dt}
=\frac{\pi^2}{T^2}-\frac{\lambda^2}{4}.
\end{equation}
For $T=2\pi/\lambda$, one may choose $V$ to be a nonzero Jacobi field vanishing at both endpoints. Thus $\gamma_z(T)$ is conjugate to $\gamma_z(0)$ along $\gamma_z$. In particular,
\begin{equation}\label{eq:central-endpoint-bound}
 \ConjRad_g(G)\le\frac{2\pi}{\lambda}.
\end{equation}
\end{lemma}
\begin{proof}
Choose a unit vector $E_0\in P$. Since $J_z$ annihilates the center, $P\perp Z(\mathfrak g)$. By~\eqref{eq:central-connection-curvature}, a field $E(t)=(dL_{\gamma_z(t)})_ea(t)$ is parallel precisely when $a'=J_za/2$. Thus the parallel transport of $E_0$ is
\begin{equation}\label{eq:central-parallel-field}
 E(t)=(dL_{\gamma_z(t)})_e e^{tJ_z/2}E_0.
\end{equation}
The parallel field $E$ has unit length and is orthogonal to $\dot\gamma_z$. Since $e^{tJ_z/2}E_0\in P$, equation~\eqref{eq:central-connection-curvature} gives
\begin{equation}\label{eq:central-parallel-curvature}
 R(E,\dot\gamma_z)\dot\gamma_z=\frac{\lambda^2}{4}E.
\end{equation}
Set $V(t)=\sin(\pi t/T)E(t)$. Since $E$ is parallel and the integrals of $\sin^2(\pi t/T)$ and $\cos^2(\pi t/T)$ are both $T/2$, equation~\eqref{eq:central-margin} follows. When $T=2\pi/\lambda$, the scalar factor solves $\eta''+\lambda^2\eta/4=0$. Equation~\eqref{eq:central-parallel-curvature} then shows that $V$ is a nonzero Jacobi field vanishing at both endpoints, proving~\eqref{eq:central-endpoint-bound}.
\end{proof}

For two-step groups and $z\in[\mathfrak g,\mathfrak g]$, this construction agrees with Eberlein's spectral description~\cite[Proposition~4.1]{Eberlein}. Lemma~\ref{lem:skew-max-plane} allows us to take $\lambda=\|J_z\|_{\op}$ whenever $J_z\ne0$.

The next family shows why the central-geodesic bound~\eqref{eq:central-endpoint-bound} alone cannot give a uniform estimate, even at fixed dimension and bracket norm.
\begin{example}\label{ex:normalized-four-dimensional}
For each $\varepsilon>0$, define a Lie bracket $\mu_\varepsilon$ on a four-dimensional Euclidean space with orthonormal basis $e_1,e_2,e_3,e_4$ by
\begin{equation}\label{eq:filiform-bracket}
 \begin{aligned}
 [e_1,e_2]&=r_\varepsilon e_3,
 & [e_1,e_3]&=s_\varepsilon e_4,\\[3pt]
 r_\varepsilon&=\frac1{\sqrt{2(1+\varepsilon^2)}},
 & s_\varepsilon&=\frac{\varepsilon}{\sqrt{2(1+\varepsilon^2)}}.
 \end{aligned}
\end{equation}
All other independent brackets vanish. Let $(N_\varepsilon,g_\varepsilon)$ be the associated simply connected metric Lie group. Its Lie algebra is three-step nilpotent, with center $\mathfrak z_\varepsilon=\mathbb Re_4$. The normalization gives $\|\mu_\varepsilon\|^2=2(r_\varepsilon^2+s_\varepsilon^2)=1$.
By~\eqref{eq:scalar}, $\Scal_{g_\varepsilon}=-1/4$.
The only unit central directions are $\pm e_4$, and
\begin{equation}
 J_{e_4}e_1=s_\varepsilon e_3,\qquad
 J_{e_4}e_3=-s_\varepsilon e_1,\qquad
 J_{e_4}e_2=J_{e_4}e_4=0.
\end{equation}
On the normal bundle along either unit-speed central geodesic, a parallel frame diagonalizes the Jacobi operator with eigenvalues $s_\varepsilon^2/4,s_\varepsilon^2/4,0$. The scalar Jacobi equations give first conjugate time $2\pi/s_\varepsilon$. As $\varepsilon\to0$, the first conjugate time tends to infinity, so central geodesics give no uniform upper bound for this family.

\end{example}

\subsection{Central extensions and horizontal lifting}
Let $(G,g)$ be a connected metric Lie group, and let $\mathfrak c$ be a linear subspace of $Z(\mathfrak g)$. The subspace $\mathfrak c$ need not be the full center. Set $W=\mathfrak c^\perp$. For $X,Y\in W$, write the orthogonal decomposition
\begin{equation}\label{eq:central-bracket-splitting}
 [X,Y]=\alpha(X,Y)+\beta(X,Y),\qquad
 \alpha(X,Y)\in W,\quad\beta(X,Y)\in\mathfrak c.
\end{equation}
The quotient map identifies $(W,\alpha)$ with the quotient Lie algebra $\mathfrak g/\mathfrak c$. Define $a=\|\alpha\|$ and $b=\|\beta\|$ using an orthonormal basis of $W$ and summing over ordered pairs. Since $\mathfrak c$ is central and the two components in~\eqref{eq:central-bracket-splitting} are orthogonal,
\begin{equation}\label{eq:center-norm-splitting}
 a^2+b^2=\|\mu\|^2.
\end{equation}

\begin{lemma}\label{lem:central-spectrum}
Use the decomposition~\eqref{eq:central-bracket-splitting} and norm convention~\eqref{eq:center-norm-splitting}. Assume $b>0$ and set $d=\dim\mathfrak c$ and $q=\dim\mathfrak g-\dim Z(\mathfrak g)$. Then $d\ge1$, $q\ge2$, and there is a unit vector $z\in\mathfrak c$ such that
\begin{equation}\label{eq:layer-frequency-bound}
 \lambda^2:=\|J_z\|_{\op}^2=\max_{\xi\in\mathfrak c,\ |\xi|=1}\|J_\xi\|_{\op}^2
 \ge\frac{b^2}{2d\lfloor q/2\rfloor}.
\end{equation}
For every $T>0$, the unit-speed central geodesic $\gamma_z:[0,T]\to G$ admits smooth normal fields $V_1,V_2$ that are pointwise orthogonal, have common length $\sin(\pi t/T)$, and vanish at both endpoints. For $\ell=1,2$,
\begin{equation}\label{eq:central-certificate}
 \frac{I_{\gamma_z,[0,T]}(V_\ell,V_\ell)}{\int_0^T|V_\ell|^2\,dt}
 =\frac{\pi^2}{T^2}-\frac{\lambda^2}{4}
 \le\frac{\pi^2}{T^2}-\frac{b^2}{8d\lfloor q/2\rfloor}.
\end{equation}
\end{lemma}
\begin{proof}
The assumption $b>0$ implies $\mathfrak c\ne\{0\}$, so $d\ge1$. Choose an orthonormal basis $z_1,\ldots,z_d$ of $\mathfrak c$. The definition of $J_z$ gives
\begin{equation}\label{eq:HS-id}
 b^2=\sum_{\ell=1}^d\|J_{z_\ell}\|_{\HS}^2.
\end{equation}
At least one $J_{z_\ell}$ is nonzero. Since a nonzero real skew-adjoint operator has rank at least $2$ and $J_{z_\ell}$ annihilates $Z(\mathfrak g)$, we have $q\ge\operatorname{rank}J_{z_\ell}\ge2$. More generally, for every $z\in\mathfrak c$, the even rank of $J_z$ gives
\begin{equation}\label{eq:central-rank-comparison}
 \|J_z\|_{\HS}^2\le2\left\lfloor\frac q2\right\rfloor\|J_z\|_{\op}^2.
\end{equation}
Choose a unit $z\in\mathfrak c$ maximizing $\|J_z\|_{\op}$ by compactness. Summing~\eqref{eq:central-rank-comparison} over the basis in~\eqref{eq:HS-id} proves~\eqref{eq:layer-frequency-bound}. By Lemma~\ref{lem:skew-max-plane}, take an orthonormal basis of a $J_z$-invariant plane on which $J_z^2=-\lambda^2 I$. Its parallel transports $E_1,E_2$ remain orthonormal. Lemma~\ref{lem:central-test} applied to $V_\ell(t)=\sin(\pi t/T)E_\ell(t)$ gives~\eqref{eq:central-certificate}.
\end{proof}

\begin{lemma}\label{lem:horizontal-index}
Let $\pi:(G,g)\to\bar G=G/\mathcal C$ be the Riemannian quotient of a connected metric Lie group by a closed connected central subgroup. Put $\mathfrak c=\operatorname{Lie}(\mathcal C)$, $d=\dim\mathfrak c$ and $b=\|\beta\|$ as in~\eqref{eq:central-bracket-splitting}. Set $\lambda=\max_{z\in\mathfrak c,\,|z|=1}\|J_z\|_{\op}$, with $\lambda=0$ if $d=0$. A unit-speed geodesic $\bar\gamma:[0,T]\to\bar G$ lifts horizontally to a unit-speed geodesic $\gamma$ starting at any prescribed point above $\bar\gamma(0)$.

Let $\bar V_1,\bar V_2$ be continuous, piecewise smooth normal fields along $\bar\gamma$ that are pointwise orthogonal, vanish at both endpoints, and have common length $\eta(t)$. Their horizontal lifts $V_1,V_2$ along $\gamma$ preserve these properties and satisfy
\begin{equation}\label{eq:lift-pair-index-estimate}
 \frac12\sum_{\ell=1}^2\bigl(I_{\gamma}(V_\ell,V_\ell)
 -I_{\bar\gamma}(\bar V_\ell,\bar V_\ell)\bigr)
 \le\frac14\min\{b^2,\,2\min\{d,2\}\lambda^2\}\int_0^T\eta^2\,dt.
\end{equation}
\end{lemma}
\begin{proof}
Completeness and the geodesic-lifting property of Riemannian submersions give the unit-speed horizontal lift $\gamma$. Horizontal lifting is a pointwise isometry, so it preserves normality, orthogonality, lengths, and vanishing endpoint values.

Translate the velocity and the lifted fields back to the identity by setting
\begin{equation}\label{eq:lift-trivialization}
 u(t)=(dL_{\gamma(t)^{-1}})_{\gamma(t)}\dot\gamma(t),\qquad
 v_\ell(t)=(dL_{\gamma(t)^{-1}})_{\gamma(t)}V_\ell(t),\quad \ell=1,2.
\end{equation}
For $\ell=1,2$, we have $u(t),v_\ell(t)\in W=\mathfrak c^\perp\subset T_eG$. For O'Neill's tensor $A$, left translation sends $A_{\dot\gamma}V_\ell$ to $\frac12\beta(u,v_\ell)$. The horizontal connection and O'Neill's curvature formula~\cite{ONeill1966} give
\begin{equation}\label{eq:horizontal-index-identity}
\begin{aligned}
 I_{\gamma,[0,T]}(V_\ell,V_\ell)
 &=I_{\bar\gamma,[0,T]}(\bar V_\ell,\bar V_\ell)
 +4\int_0^T|A_{\dot\gamma}V_\ell|^2\,dt\\
 &=I_{\bar\gamma,[0,T]}(\bar V_\ell,\bar V_\ell)
 +\int_0^T|\beta(u,v_\ell)|^2\,dt.
\end{aligned}
\end{equation}
Identity~\eqref{eq:horizontal-index-identity} is the horizontal case of O'Neill's index form comparison~\cite{ONeill1967} in the Lie group formulation of Le Brigant, Lichtenfelz and Preston~\cite{LeBrigantLichtenfelzPreston2026} (see Theorem~2.1, formula~(2.4), in the preprint). We use orthogonality to bound the error in~\eqref{eq:lift-pair-index-estimate}.

For $\eta>0$, the vectors $u,v_1/\eta,v_2/\eta$ are orthonormal in $W$. In a basis beginning with these three vectors, the ordered-pair sum defining $b^2$ counts each of the two relevant brackets twice. Thus $\sum_\ell|\beta(u,v_\ell)|^2\le b^2\eta^2/2$.

For the spectral estimate, still assuming $\eta>0$, restrict $B_u:v\mapsto\beta(u,v)$ to $P=\operatorname{span}\{v_1,v_2\}$. By duality, $|\langle B_uv,z\rangle|=|\langle J_zu,v\rangle|\le\lambda|z||v|$ for $z\in\mathfrak c$. Since $B_u|_P$ has rank at most $\min\{d,2\}$,
\begin{equation}\label{eq:beta-pair-bound}
 \sum_{\ell=1}^2|\beta(u,v_\ell)|^2
 =\eta^2\|B_u|_P\|_{\HS}^2
 \le\min\{d,2\}\lambda^2\eta^2.
\end{equation}
Both bounds hold trivially at $\eta=0$. Averaging~\eqref{eq:horizontal-index-identity} over the two fields proves~\eqref{eq:lift-pair-index-estimate}.
\end{proof}
The lifting estimate allows us to recover a uniform bound for the family in Example~\ref{ex:normalized-four-dimensional}. The calculation illustrates the choice of layer in the proof of Theorem~\ref{thm:main-a}.
\begin{example}\label{ex:four-dimensional-layer-selection}
Retain $(N_\varepsilon,g_\varepsilon)$ and $r_\varepsilon,s_\varepsilon$ from~\eqref{eq:filiform-bracket}. The central subgroup $\mathcal Z_\varepsilon=\exp^{\mathrm{Lie}}(\mathbb Re_4)$ is closed and connected. Give $\bar N_\varepsilon=N_\varepsilon/\mathcal Z_\varepsilon$ the quotient metric. In the decomposition~\eqref{eq:central-bracket-splitting} with $\mathfrak c=\mathbb Re_4$, we have
\begin{equation}
 a^2=\|\alpha\|^2=2r_\varepsilon^2,
 \qquad b^2=\|\beta\|^2=2s_\varepsilon^2.
\end{equation}
The quotient $\bar N_\varepsilon$ has bracket $[e_1,e_2]=r_\varepsilon e_3$. For $T>0$, along $\bar\gamma(t)=\exp_{\bar N_\varepsilon}^{\mathrm{Lie}}(te_3)$, apply the construction in Lemma~\ref{lem:central-test} with initial parallel-frame vectors $e_1,e_2$. Since $J_{e_3}^2=-r_\varepsilon^2 I$ on their invariant plane, the resulting normal fields $\bar V_1,\bar V_2$ are orthogonal and each has length $\eta(t)=\sin(\pi t/T)$ and index quotient $\pi^2/T^2-r_\varepsilon^2/4$. Let $\gamma$ be the horizontal lift of $\bar\gamma$ and $V_1,V_2$ the horizontal lifts of these fields. Lemma~\ref{lem:horizontal-index} gives
\begin{equation}\label{eq:filiform-lifted-index}
 \frac12\sum_{\ell=1}^2
 \frac{I_{\gamma,[0,T]}(V_\ell,V_\ell)}{\int_0^T|V_\ell|^2\,dt}
 \le\frac{\pi^2}{T^2}-\frac{r_\varepsilon^2}{4}
       +\frac{s_\varepsilon^2}{2}.
\end{equation}
Choose the lifted field with the smaller index quotient and denote it by $V$. A test field $W$ along the original group's unit central direction $e_4$ satisfies
\begin{equation}\label{eq:filiform-central-index}
 \frac{I(W,W)}{\int_0^T|W|^2\,dt}
 =\frac{\pi^2}{T^2}-\frac{s_\varepsilon^2}{4}.
\end{equation}
Set $A_\varepsilon=(r_\varepsilon^2-2s_\varepsilon^2)/4$ and $B_\varepsilon=s_\varepsilon^2/4$. Although $A_\varepsilon$ may be negative, the normalization $r_\varepsilon^2+s_\varepsilon^2=1/2$ gives
\begin{equation}\label{eq:filiform-gap-combination}
\begin{gathered}
 A_\varepsilon+3B_\varepsilon
 =\frac{r_\varepsilon^2+s_\varepsilon^2}{4}=\frac18,\\
 \max\{A_\varepsilon,B_\varepsilon\}
 \ge\frac{A_\varepsilon+3B_\varepsilon}{4}=\frac1{32}.
\end{gathered}
\end{equation}
Thus, for every $T>\pi/\sqrt{\max\{A_\varepsilon,B_\varepsilon\}}$, at least one of $I(V,V)$ and $I(W,W)$ is strictly negative. Theorem~\ref{thm:negative-index-criterion}, followed by letting $T$ decrease to this threshold, yields
\begin{equation}\label{eq:filiform-uniform-bound}
 \ConjRad_{g_\varepsilon}(N_\varepsilon)\sqrt{-\Scal_{g_\varepsilon}}
 \le\frac{\pi}{2\sqrt{\max\{A_\varepsilon,B_\varepsilon\}}}
 \le2\sqrt2\,\pi.
\end{equation}
Here $d_2=d_3=1$, $q_2^{\mathrm{eff}}=2$, and $q_3^{\mathrm{eff}}=3$, so~\eqref{eq:filiform-uniform-bound} agrees with Theorem~\ref{thm:main-a}. The weighted identity~\eqref{eq:filiform-gap-combination} motivates the layer selection in its proof.
\end{example}

\subsection{The lower central series and Theorem A}
\begin{proof}[Proof of Theorem~\ref{thm:main-a}]
Passing to the universal cover preserves the conjugate radius, so we may assume that $N$ is simply connected. Set
\begin{equation}
 E_i:=\mathfrak n^i\cap(\mathfrak n^{i+1})^\perp,
 \qquad 1\le i\le s.
\end{equation}
Since $\mathfrak n^{i+1}\subset\mathfrak n^i$, we have the orthogonal decomposition $\mathfrak n^i=E_i\oplus\mathfrak n^{i+1}$. Together with $\mathfrak n^{s+1}=0$ and the definition of $d_i$, this gives
\begin{equation}\label{eq:layer-orthogonal-decomposition}
 \mathfrak n=E_1\oplus\cdots\oplus E_s,
 \qquad
 \dim E_i=\dim(\mathfrak n^i/\mathfrak n^{i+1})=d_i.
\end{equation}
Each $\mathfrak n^i$ is an ideal. Since $\exp^{\mathrm{Lie}}:\mathfrak n\to N$ is a diffeomorphism, $N_i:=\exp^{\mathrm{Lie}}(\mathfrak n^i)$ is a closed connected normal subgroup. Give $G_i=N/N_{i+1}$ the left-invariant metric induced by the quotient inner product. The group $G_i$ is simply connected, and its metric Lie algebra $\mathfrak g_i=\mathfrak n/\mathfrak n^{i+1}$ is isometric, as an inner product space, to $E_1\oplus\cdots\oplus E_i$. The natural quotient maps form the tower
\begin{equation}\label{eq:layer-group-tower}
 N=G_s\longrightarrow\cdots\longrightarrow G_2\longrightarrow G_1.
\end{equation}
For $2\le i\le s$, write $\pi_i:G_i\to G_{i-1}$. Under the identification in~\eqref{eq:layer-orthogonal-decomposition}, $(d\pi_i)_e$ is an orthogonal projection. The homomorphism property and left invariance of the metrics therefore make $\pi_i$ a Riemannian submersion. Its closed connected kernel $N_i/N_{i+1}$ has dimension $d_i$ and is central because $[\mathfrak n,\mathfrak n^i]=\mathfrak n^{i+1}$. Its Lie algebra is
\begin{equation}\label{eq:layer-central-kernel}
 \mathfrak c_i=\ker(d\pi_i)_e
 =\mathfrak n^i/\mathfrak n^{i+1}\simeq E_i.
\end{equation}
The subspace $\mathfrak c_i$ need not be the full center. The quantity $q_i^{\mathrm{eff}}$ is still defined using the codimension of $Z(\mathfrak g_i)$.

\smallskip\noindent\emph{Step 1. Decompose the squared bracket norm into orthogonal layers.}
Let $P_i$ be orthogonal projection onto $E_i$. Since $[\mathfrak n,\mathfrak n^i]\subseteq\mathfrak n^{i+1}$, the component $P_i\mu$ vanishes whenever either input belongs to $\mathfrak n^i$. Its restriction to $E_1\oplus\cdots\oplus E_{i-1}$ is exactly the vertical component of the bracket for $\pi_i$. Since $\mu$ takes values in $\mathfrak n^2$, orthogonality gives
\begin{equation}\label{eq:layer-energy-total}
 b_i^2:=\|P_i\mu\|^2\quad(2\le i\le s),\qquad
 \sum_{i=2}^s b_i^2=\|\mu\|^2.
\end{equation}
The lower central series decreases strictly until it reaches zero. Hence $P_i[\mathfrak n,\mathfrak n]=E_i\ne0$ for $2\le i\le s$, and $b_i>0$.

\smallskip\noindent\emph{Step 2. Construct and lift pairs of test fields.}
Let $\lambda_i$ denote the maximum of $\|J_z\|_{\op}$ over unit $z\in\mathfrak c_i$, computed in $\mathfrak g_i$. Lemma~\ref{lem:central-spectrum} gives $b_i^2\le h_i\lambda_i^2$. For $T>0$ set $\eta(t)=\sin(\pi t/T)$. The same lemma gives a unit-speed central geodesic $\bar\gamma_i$ in $G_i$ and two pointwise orthogonal normal fields of length $\eta$ with
\begin{equation}\label{eq:layer-quotient-index}
 \frac{I_{\bar\gamma_i}(\bar V_{i,\ell},\bar V_{i,\ell})}{\int_0^T\eta^2\,dt}
 =\frac{\pi^2}{T^2}-\frac{\lambda_i^2}{4},\qquad \ell=1,2.
\end{equation}
Lift the geodesic and both fields horizontally through~\eqref{eq:layer-group-tower} to $\gamma_i,V_{i,1},V_{i,2}$ in $N$. At each layer $j>i$, Lemma~\ref{lem:horizontal-index} increases the upper bound on the average index quotient by at most $m_j\lambda_j^2/4$. Thus
\begin{equation}\label{eq:layer-lifted-index}
 Q_i(T):=\frac{\sum_{\ell=1}^2 I_{\gamma_i}(V_{i,\ell},V_{i,\ell})}{2\int_0^T\eta^2\,dt}
 \le\frac{\pi^2}{T^2}-\frac{\Delta_i}{4},\qquad
 \Delta_i:=\lambda_i^2-\sum_{j=i+1}^s m_j\lambda_j^2.
\end{equation}

\smallskip\noindent\emph{Step 3. Select a layer.}
Set $\Delta_*=\max_{2\le i\le s}\Delta_i$. This is positive since $\Delta_s=\lambda_s^2>0$. Put $U_i=\Delta_*+\sum_{j=i}^s m_j\lambda_j^2$ for $2\le i\le s+1$. Then $\lambda_i^2\le U_{i+1}$, so $U_i=U_{i+1}+m_i\lambda_i^2\le(1+m_i)U_{i+1}$. Iterating from $U_{s+1}=\Delta_*$ yields
\begin{equation}\label{eq:layer-gap-bound}
 \lambda_i^2\le\Delta_*\prod_{j=i+1}^s(1+m_j).
\end{equation}
Using~\eqref{eq:layer-energy-total} and the bounds on $b_i$ gives
\begin{equation}\label{eq:layer-weighted-identity}
 \|\mu\|^2\le\sum_{i=2}^s h_i\lambda_i^2
 \le\Delta_*\sum_{i=2}^s h_i\prod_{j=i+1}^s(1+m_j).
\end{equation}
Choose $i$ attaining $\Delta_*$. For every $T>2\pi/\sqrt{\Delta_*}$, equation~\eqref{eq:layer-lifted-index} gives $Q_i(T)<0$. At least one field has negative index form. Theorem~\ref{thm:negative-index-criterion} and the limit $T\downarrow2\pi/\sqrt{\Delta_*}$ give $\ConjRad_g(N)\le2\pi/\sqrt{\Delta_*}$. Multiplying by $\|\mu\|/2$ and using~\eqref{eq:layer-weighted-identity} proves~\eqref{eq:layered-main}.
\end{proof}

\begin{proof}[Proof of Corollary~\ref{cor:dimension-bound}]
Set $q_i=\sum_{j<i}d_j$ for $2\le i\le s+1$. Since $\mathfrak c_i\subseteq Z(\mathfrak g_i)$ has dimension $d_i$, we have $q_i^{\mathrm{eff}}\le q_i$. Also $1+m_i\le 3^{d_i}$, since $1+m_i$ is $3$ for $d_i=1$ and $5$ otherwise. Therefore
\begin{equation}\label{eq:dimension-block}
 h_i\prod_{j=i+1}^s(1+m_j)
 \le 2d_i\lfloor q_i/2\rfloor\,3^{n-q_i-d_i}
 \le 2\sum_{r=q_i}^{q_i+d_i-1}\lfloor r/2\rfloor\,3^{n-1-r}.
\end{equation}
The last sum has $d_i$ terms, each at least $\lfloor q_i/2\rfloor\,3^{n-q_i-d_i}$ before multiplication by $2$. The intervals partition $\{d_1,\ldots,n-1\}$. We have $d_1\ge2$, since otherwise $\mathfrak n=\mathbb RX+\mathfrak n^2$ would imply $\mathfrak n^2\subseteq\mathfrak n^3$ and hence $\mathfrak n^2=0$ by nilpotency. Summing and applying~\eqref{eq:layered-main} gives the first bound in~\eqref{eq:Cn}. For the second, factor out $3^{n-3}$, put $k=r-2$, and use
\begin{equation}\label{eq:dimension-series}
 2\sum_{k=0}^\infty(1+\lfloor k/2\rfloor)3^{-k}
 =2(1+1/3)\sum_{\ell=0}^\infty(\ell+1)9^{-\ell}=\frac{27}{8}.\qedhere
\end{equation}
\end{proof}

\section{Lower bounds for geodesic loop lengths and injectivity radii}\label{sec:local-geometry}

We first use periodicity of the left-trivialized velocity to bound loop lengths. We then apply the pointwise form of Klingenberg's lemma recalled in Section~\ref{sec:radii-prelim}. Throughout this section $\Lambda=\|\mu\|$.

\subsection{A lower bound for geodesic loop lengths}\label{sec:loop-length-proof}
\begin{proof}[Proof of Theorem~\ref{thm:main-b}]
Let $\gamma$ be a unit-speed geodesic loop of length $L$ based at the identity after left translation. Section~\ref{sec:radii-prelim} shows that $\gamma$ extends to a smooth $L$-periodic geodesic. Its left-trivialized velocity $u=(dL_{\gamma^{-1}})_\gamma\dot\gamma$ is therefore $L$-periodic. If $u$ were constant, $\gamma(L)=\exp^{\mathrm{Lie}}(Lu(0))=e$ would contradict injectivity of $\exp^{\mathrm{Lie}}$ since $|u(0)|=1$.

By~\eqref{eq:left-invariant-connection}, the Euler--Arnold equation is $u'=\ad_u^*u$. For fixed $z\in\mathfrak g$ let $S_z=(\ad_z+\ad_z^*)/2$. Then
\begin{equation}\label{eq:periodic-euler}
 \langle u',z\rangle=-\langle S_z u,u\rangle,\qquad
 \langle u'',z\rangle=-2\langle S_z u,u'\rangle.
\end{equation}
For orthonormal $v,w$, the two equal off-diagonal entries of $S_z$ give $2|\langle S_zv,w\rangle|^2\le\|S_z\|_{\HS}^2$. Since $u'\perp u$, for $|z|=1$ we obtain
\begin{equation}\label{eq:velocity-period-bound}
 |\langle u'',z\rangle|\le\sqrt2\,\|S_z\|_{\HS}|u'|
 \le\sqrt2\,\|\ad_z\|_{\HS}|u'|\le\Lambda |u'|
\end{equation}
by~\eqref{eq:ad-half}. This also holds when $u'=0$ by~\eqref{eq:periodic-euler}. In the nilpotent case $\operatorname{tr}((\ad_z)^2)=0$, so
\begin{equation}\label{eq:nilpotent-symmetric}
 \|S_z\|_{\HS}^2
 =\tfrac12\bigl(\|\ad_z\|_{\HS}^2+\operatorname{tr}((\ad_z)^2)\bigr)
 \le\Lambda^2/4.
\end{equation}
Taking the supremum over unit $z$ gives $|u''|\le\Lambda |u'|$ in general and $|u''|\le(\Lambda/\sqrt2)|u'|$ in the nilpotent case.

The periodic Wirtinger inequality applied to the mean-zero function $u'$ gives
\begin{equation}\label{eq:period-wirtinger}
 \frac{2\pi}{L}\|u'\|_{L^2(0,L)}\le\|u''\|_{L^2(0,L)}.
\end{equation}
Since $u$ is nonconstant, $\|u'\|_{L^2(0,L)}>0$. The two pointwise bounds now give~\eqref{eq:loop-general} and~\eqref{eq:loop-nilpotent}.
\end{proof}

These estimates are related to Yorke's period bound~\cite[Theorem, p.~509]{Yorke1969}, which states that every nonconstant periodic solution of $x'=F(x)$ in Euclidean space has period at least $2\pi/K$ if $F$ is $K$-Lipschitz.

\subsection{Injectivity radius lower bounds}
\begin{proof}[Proof of Theorem~\ref{thm:main-c}]
By Lemma~\ref{lem:curv-der} and Rauch comparison,
\begin{equation}\label{eq:rauch-refined}
 \ConjRad_{g,e}(N)\ge 2\pi/\Lambda.
\end{equation}
If $\rho=\InjRad_{g,e}(N)<\sqrt2\,\pi/\Lambda$, then $\rho$ is strictly smaller than the conjugate radius at $e$. Klingenberg's lemma gives a loop of length $2\rho$, contradicting~\eqref{eq:loop-nilpotent} since $\exp^{\mathrm{Lie}}$ is a global diffeomorphism. Left invariance and $\sqrt{-\Scal_g}=\Lambda/2$ give~\eqref{eq:inj-general}.
\end{proof}

To prove Corollary~\ref{cor:three-step}, we compare loop lengths directly with the conjugate radius. The variation below uses the three layers of the lower central series.

\begin{lemma}\label{lem:three-step-loop}
On a simply connected three-step nilpotent Lie group with a left-invariant metric, every nonconstant geodesic loop of length $L$ satisfies
\begin{equation}\label{eq:three-step-loop}
 L>4\sqrt3\,\ConjRad_g(N).
\end{equation}
\end{lemma}
\begin{proof}
Use the orthogonal splitting $\mathfrak n=E_1\oplus E_2\oplus E_3$ from~\eqref{eq:layer-orthogonal-decomposition}, where $E_3=\mathfrak n^3$ is central. Let $P_3$ be projection onto $E_3$ and set
\begin{equation}\label{eq:three-step-defect}
 \beta=\max\{|P_3[v,w]|:v,w\in E_1,\ |v|=|w|=1\}.
\end{equation}
Suppose a loop of length $L$ exists and parametrize it by arc length.

Translate the loop to the identity and write $\gamma=\exp^{\mathrm{Lie}}(x+y+z)$ with $x,y,z$ in $E_1,E_2,E_3$, respectively. All three curves vanish at $0$ and $L$. Write $u=u_1+u_2+u_3$ for the left-trivialized velocity. By the Euler--Arnold equation and centrality, $u_3$ is constant.

Consider the fixed-endpoint variation $\gamma_r=\exp^{\mathrm{Lie}}(A_r)$ with $A_r=e^rx+e^{2r}y+e^{3r}z$. The left-trivialized differential of the Lie exponential is $\int_0^1 e^{-\tau\ad_{A_r}}\,d\tau$~\cite[Theorem~2.14.3]{Varadarajan1974}. Since $(\ad_{A_r})^3=0$, the left-trivialized velocity is
\begin{equation}\label{eq:three-step-variation}
 u(r)=A_r'-\tfrac12[A_r,A_r']+\tfrac16[A_r,[A_r,A_r']],
\end{equation}
where primes denote time derivatives. In particular $u_1=x'$. In the third component only $C=-P_3[x,x']/2$ has weight two. All other terms have weight three since $[E_1,E_2]\subseteq E_3$ and $[E_2,E_2]=0$. Thus
\begin{equation}\label{eq:three-step-components}
 u(r)=e^r u_1+e^{2r}u_2+e^{3r}u_3+(e^{2r}-e^{3r})C.
\end{equation}
Differentiating the energy at $r=0$ and using stationarity gives
\begin{equation}\label{eq:three-step-energy}
 \int_0^L (|u_1|^2+2|u_2|^2+3|u_3|^2)\,dt
 =\int_0^L\langle u_3,C\rangle\,dt.
\end{equation}
In the last integral we may replace $x$ by $x-\bar x$, where $\bar x=L^{-1}\int_0^L x\,dt$, since $u_3$ is constant and $\int_0^L x'\,dt=0$. Cauchy--Schwarz and periodic Wirtinger give
\begin{equation}\label{eq:three-step-area}
 \left|\int_0^L\langle u_3,C\rangle\,dt\right|
 \le\frac{\beta|u_3|}{2}\|x-\bar x\|_{L^2}\|x'\|_{L^2}
 \le\frac{\beta|u_3|L}{4\pi}\int_0^L|u_1|^2\,dt.
\end{equation}
Put $c=|u_3|$ and $A=\int_0^L|u_1|^2\,dt$. Unit speed,~\eqref{eq:three-step-energy}, and~\eqref{eq:three-step-area} give $0<L\le\int_0^L(|u_1|^2+2|u_2|^2+3|u_3|^2)\,dt\le\beta cLA/(4\pi)$, so $\beta,c,A>0$ and $A+3Lc^2\le\beta cLA/(4\pi)$. Unit speed gives $A\le L(1-c^2)$, so $0<c<1$ and
\begin{equation}\label{eq:three-step-factor}
 \frac{\beta L}{4\pi}\ge\frac1c+\frac{3Lc}{A}
 \ge\frac1c+\frac{3c}{1-c^2}>\frac1c+3c\ge2\sqrt3.
\end{equation}

Choose a maximizing pair $v,w$ in~\eqref{eq:three-step-defect}. The unit central vector $Z=P_3[v,w]/\beta$ satisfies $\|J_Z\|_{\op}\ge\langle J_Zv,w\rangle=\beta$. Lemmas~\ref{lem:skew-max-plane} and~\ref{lem:central-test} give $\ConjRad_g(N)\le2\pi/\beta$. Combining this with $\beta L>8\sqrt3\,\pi$ proves~\eqref{eq:three-step-loop}.
\end{proof}

In particular, if $[E_1,E_1]\subseteq E_2$ for the orthogonal splitting above, then $\beta=0$, so the group admits no nonconstant geodesic loops.

\begin{proof}[Proof of Corollary~\ref{cor:three-step}]
If the injectivity radius were strictly smaller than the conjugate radius, Klingenberg's lemma and left invariance would give a loop of length $2\InjRad_g(N)$, contradicting Lemma~\ref{lem:three-step-loop}. Thus the radii coincide by~\eqref{eq:radius-order}. The lower bound follows from~\eqref{eq:rauch-refined} and~\eqref{eq:scalar}.
\end{proof}

\subsection{The almost abelian case}\label{sec:almost-abelian}
Scaling the component in the abelian ideal rules out nonconstant loops at every step. Nilpotency enters the curvature estimate and the construction of metrics approaching the lower bound.

\begin{proof}[Proof of Proposition~\ref{prop:almost-abelian}]
Let $\mathfrak a$ be the abelian ideal, choose a unit $X\perp\mathfrak a$, and set $T=\ad_X|_{\mathfrak a}$. By simple connectivity, $N$ is the semidirect product $\mathbb R\ltimes\mathfrak a$ with multiplication $(r,v)(s,w)=(r+s,v+e^{rT}w)$. Left translation gives the energy of a curve $(r(t),v(t))$ as
\begin{equation}\label{eq:almost-abelian-energy}
 \tfrac12\int_0^L\bigl(|r'|^2+|e^{-rT}v'|^2\bigr)\,dt.
\end{equation}
For a loop based at $(0,0)$ the variation $(r,v)\mapsto(r,e^\tau v)$ fixes the endpoints. Stationarity at $\tau=0$ gives $\int_0^L|e^{-rT}v'|^2\,dt=0$, so $v\equiv0$. Then $r''=0$ and the endpoint conditions give $r\equiv0$. There are no nonconstant geodesic loops, hence Klingenberg's lemma gives equality of the radii.

Write $T=S+W$ with $S^*=S$ and $W^*=-W$. For $a,b\in\mathfrak a$ the Koszul formula gives
\begin{equation}\label{eq:almost-abelian-connection}
 \nabla_XX=0,\quad \nabla_Xa=Wa,\quad
 \nabla_aX=-Sa,\quad \nabla_ab=\langle Sa,b\rangle X.
\end{equation}
Consequently, for orthonormal $a,b\in\mathfrak a$,
\begin{equation}\label{eq:almost-abelian-curvature}
 \begin{aligned}
 K_g(X\wedge a)&=|Wa|^2-|Ta|^2,\qquad \langle R(X,a)a,b\rangle=0,\\
 K_g(a\wedge b)&=\langle Sa,b\rangle^2-\langle Sa,a\rangle\langle Sb,b\rangle.
 \end{aligned}
\end{equation}
Every plane contains a unit $a\in\mathfrak a$. Writing its other unit basis vector as a linear combination of $X$ and $b$ expresses its curvature as a convex combination of the two values above. Since $T$ is nilpotent, $0=\operatorname{tr}(T^2)=\|S\|_{\HS}^2-\|W\|_{\HS}^2$, and hence
\begin{equation}\label{eq:almost-abelian-norm}
 \|S\|_{\HS}^2=\|W\|_{\HS}^2=\tfrac12\|T\|_{\HS}^2=\tfrac14\Lambda^2.
\end{equation}
Here $\Lambda^2=2\|T\|_{\HS}^2$ because the only contributing brackets are $[X,a]$ and $[a,X]$ for $a$ in an orthonormal basis of $\mathfrak a$. The first curvature in~\eqref{eq:almost-abelian-curvature} is at most $\|W\|_{\op}^2\le\|W\|_{\HS}^2/2$ since the nonzero singular values of $W$ occur in pairs. The second is minus the determinant of the compression of $S$ to $\operatorname{span}\{a,b\}$. If the compression has eigenvalues $\sigma_1,\sigma_2$, then $-\sigma_1\sigma_2\le(\sigma_1^2+\sigma_2^2)/2\le\|S\|_{\HS}^2/2$. Thus $K_g(\sigma)\le\Lambda^2/8$. Rauch comparison and~\eqref{eq:scalar} prove~\eqref{eq:almost-abelian-radii}.

To prove sharpness, we vary only the inner product on the fixed Lie algebra. Keep $X$ and choose a Jordan basis of $T$ on $\mathfrak a$. Choose one terminal pair $Te=z$, $Tz=0$ in a nontrivial chain. Rescale successive vectors in each chain so that this coefficient is $1$ and every other nonzero coefficient is $\varepsilon>0$. Declaring the resulting basis together with $X$ orthonormal gives a metric $g_\varepsilon$ on $N$. The terminal vector $z$ is unit and central, and $\|J_z\|_{\op}\ge\langle J_zX,e\rangle=1$. Hence Lemmas~\ref{lem:skew-max-plane} and~\ref{lem:central-test} give $\ConjRad_{g_\varepsilon}(N)\le2\pi$. For $k=\operatorname{rank}T$ we have $\|T\|_{\HS}^2=1+(k-1)\varepsilon^2$, so
\begin{equation}\label{eq:almost-abelian-sharpness}
 \sqrt2\,\pi\le\ConjRad_{g_\varepsilon}(N)\sqrt{-\Scal_{g_\varepsilon}}
 \le\sqrt2\,\pi\sqrt{1+(k-1)\varepsilon^2}.
\end{equation}
Letting $\varepsilon\downarrow0$ proves the infimum assertion. In Example~\ref{ex:normalized-four-dimensional} the ideal is $\operatorname{span}\{e_2,e_3,e_4\}$. Up to scaling, this construction makes the ratio of the first bracket coefficient to the second tend to zero, whereas Example~\ref{ex:normalized-four-dimensional} considers the opposite limit.
\end{proof}

\section{Two-step radius estimates and rigidity}\label{sec:two-step}
In step two the quotient tower consists of a single central extension. Its largest central frequency controls the upper bound in Theorem~\ref{prop:two-step-bound} and determines both radii in Corollary~\ref{cor:two-step-sharp-injectivity}.

\subsection{Upper bounds and H-type rigidity}\label{sec:heisenberg}
We first describe the equality models in Theorem~\ref{prop:two-step-bound}. A nonabelian two-step metric Lie algebra $\mathfrak n=\mathfrak v\oplus\mathfrak z$, where $\mathfrak z=Z(\mathfrak n)$ and $\mathfrak v=\mathfrak z^\perp$, is of H-type if its central operators satisfy
\begin{equation}\label{eq:h-type-normalization}
 J_z^2|_{\mathfrak v}=-|z|^2I_{\mathfrak v},\qquad z\in\mathfrak z.
\end{equation}
This condition implies $[\mathfrak n,\mathfrak n]=\mathfrak z$ and fixes the normalization. Denote the associated simply connected metric Lie group by $(N_{\mathrm{ht}},g_{\mathrm{ht}})$.

For a simply connected normalized H-type group $(N,g)$, put $p=\dim\mathfrak z$ and $q=\dim\mathfrak v$, with $q$ even. Walschap~\cite[Theorem~2.9]{Walschap1997} gives first conjugate and cut times $2\pi/|Z_0|$ for a unit-speed geodesic with nonzero central initial component $Z_0$. Horizontal geodesics project isometrically to Euclidean lines in $N/Z(N)$ and therefore minimize on every segment. Since $|Z_0|\le1$, with equality in central directions, the infimum of the finite first conjugate and cut times is $2\pi$. For an orthonormal basis $z_1,\ldots,z_p$ of the center, each $J_{z_\alpha}$ is orthogonal on $\mathfrak v$ by~\eqref{eq:h-type-normalization}. Thus $\|\mu\|^2=\sum_{\alpha=1}^p\|J_{z_\alpha}\|_{\HS}^2=pq$, and
\begin{equation}\label{eq:h-type-radii}
\begin{gathered}
 \InjRad_g(N)=\ConjRad_g(N)=2\pi,\\
 -\Scal_g=\frac{pq}{4},
 \qquad \ConjRad_g(N)\sqrt{-\Scal_g}=\pi\sqrt{pq}.
\end{gathered}
\end{equation}
By~\eqref{eq:h-type-radii}, normalized H-type groups attain the first upper bound in~\eqref{eq:2step}.

\begin{proof}[Proof of Theorem~\ref{prop:two-step-bound}]
In the two-step case, $s=2$, $d_2=p$, and $q_2^{\mathrm{eff}}=q$, so Theorem~\ref{thm:main-a} gives the first inequality in~\eqref{eq:2step}. The second follows from $2\lfloor q/2\rfloor\le q$, $p+q\le n$, and $pq\le(p+q)^2/4$.

Suppose now that $q$ is even and equality holds in the first inequality, so $\ConjRad_g(N)\sqrt{-\Scal_g}=\pi\sqrt{pq}$. Pass to the simply connected cover and put $\mathfrak d=[\mathfrak n,\mathfrak n]$, $\mathfrak v=Z(\mathfrak n)^\perp$, and $\mathfrak a=Z(\mathfrak n)\cap\mathfrak d^\perp$. Then $\mathfrak n=(\mathfrak v\oplus\mathfrak d)\oplus\mathfrak a$ is an orthogonal direct sum of ideals, with a Euclidean factor of dimension $n-p-q$. Put $\Lambda=\|\mu\|$. Since $J_z$ depends only on the projection of $z$ onto $\mathfrak d$, the frequency in Corollary~\ref{cor:two-step-sharp-injectivity} satisfies
\begin{equation}\label{eq:two-step-max-central-frequency}
 \lambda_*=\max_{\substack{z\in\mathfrak d\\|z|=1}}\|J_z\|_{\op}>0.
\end{equation}
By compactness the maximum is attained. Lemmas~\ref{lem:skew-max-plane} and~\ref{lem:central-test} give $\pi\sqrt{pq}\le\pi\Lambda/\lambda_*$, so $pq\lambda_*^2\le\Lambda^2$. For any orthonormal basis $z_1,\ldots,z_p$ of $\mathfrak d$,~\eqref{eq:operator-norm-comparison} gives
\begin{equation}\label{eq:two-step-upper-equality-chain}
 \Lambda^2=\sum_{\alpha=1}^p\|J_{z_\alpha}\|_{\HS}^2
 \le pq\lambda_*^2\le\Lambda^2.
\end{equation}
Equality holds throughout. Extending any unit $z\in\mathfrak d$ to such a basis, and using that every summand is at most $q\lambda_*^2$, gives $\|J_z\|_{\HS}^2=q\lambda_*^2$. All $q$ singular values of $J_z|_{\mathfrak v}$ therefore equal $\lambda_*$. By homogeneity in $z$,
\begin{equation}\label{eq:two-step-upper-h-type-identity}
 J_z^2|_{\mathfrak v}=-\lambda_*^2|z|^2I_{\mathfrak v},
 \qquad z\in\mathfrak d.
\end{equation}
Rescaling the metric on the first factor by $\lambda_*^2$ makes it an H-type metric, proving necessity in~\eqref{eq:two-step-upper-h-type-rigidity}.

Conversely,~\eqref{eq:h-type-radii} gives equality for the H-type factor. Scaling, Euclidean factors, and Riemannian coverings preserve the normalized conjugate radius.
\end{proof}

The normalized H-type model with $p=1$ and $q=2m$, $m\ge1$, is the standard Heisenberg group $(H^{2m+1},g_H)$. Its metric has an orthonormal basis $x_1,y_1,\ldots,x_m,y_m,z$ with
\begin{equation}\label{eq:heis-standard-bracket}
 [x_j,y_k]=\delta_{jk}z,\qquad
 [x_j,x_k]=[y_j,y_k]=[z,x_j]=[z,y_j]=0.
\end{equation}

For $(N,g)=(H^3,g_H)^m$, $m\ge2$, the product Jacobi equation and~\eqref{eq:h-type-radii} give $\ConjRad_g(N)\sqrt{-\Scal_g}=\pi\sqrt{2m}$. Since $p=m$ and $q=2m$, the upper bound~\eqref{eq:2step} is $\pi m\sqrt2$, larger than the exact value by a factor $\sqrt m$.

\begin{remark}\label{rem:odd-codimension}
The first inequality in~\eqref{eq:2step} admits a spectral equality criterion for every $q$. Put $\mathfrak d=[\mathfrak n,\mathfrak n]$, $\mathfrak v=Z(\mathfrak n)^\perp$ and $r=2\lfloor q/2\rfloor$. Equality holds if and only if, on $\mathfrak v$,
\begin{equation}\label{eq:all-codimensions}
 \operatorname{rank}J_z=r,\qquad J_z^3=-\lambda_*^2|z|^2J_z
 \qquad (0\ne z\in\mathfrak d).
\end{equation}
Indeed, by Corollary~\ref{cor:two-step-sharp-injectivity} on the universal cover, the normalized conjugate radius is $\pi\|\mu\|/\lambda_*$. For any orthonormal basis $z_1,\ldots,z_p$ of $\mathfrak d$, skew-adjointness gives
\begin{equation}\label{eq:all-codimensions-bound}
 \|\mu\|^2=\sum_{\alpha=1}^p\|J_{z_\alpha}\|_{\HS}^2
 \le pr\lambda_*^2.
\end{equation}
Equality in the first bound of~\eqref{eq:2step} is equivalent to equality in~\eqref{eq:all-codimensions-bound}, which holds precisely when each summand equals $r\lambda_*^2$. Since any unit $z\in\mathfrak d$ extends to such a basis, this means that $J_z$ has exactly $r$ nonzero singular values, all equal to $\lambda_*$. By skew-adjointness and homogeneity this is equivalent to~\eqref{eq:all-codimensions}.

In the equality case the factor $\mathfrak v\oplus\mathfrak d$ has constant $J$-spectrum on the unit sphere of $\mathfrak d$ and no nontrivial abelian direct factor. It is H-like in the sense of Kriloff and Payne~\cite[Definition~1.1]{KriloffPayne}. For even $q$ we recover the scaled H-type condition. For odd $q$, each $J_z$ with $0\ne z\in\mathfrak d$ has a one-dimensional kernel on $\mathfrak v$.

For example, let $N$ be the simply connected free two-step nilpotent Lie group on three generators, with orthonormal basis $e_1,e_2,e_3,z_1,z_2,z_3$ and nonzero basic brackets $[e_1,e_2]=z_3$, $[e_2,e_3]=z_1$, $[e_3,e_1]=z_2$. Then $p=q=3$, $\|\mu\|^2=6$, and $\lambda_*=1$. By Corollary~\ref{cor:two-step-sharp-injectivity}, $\ConjRad_g(N)\sqrt{-\Scal_g}=\pi\sqrt6=\pi\sqrt{2p\lfloor q/2\rfloor}$. Thus $N$ attains the upper bound although it is not of H-type.
\end{remark}

\subsection{Exact radii and sharp lower bounds}\label{sec:two-step-lower}
\begin{proof}[Proof of Corollary~\ref{cor:two-step-sharp-injectivity}]
Write $\mathfrak z=Z(\mathfrak n)$ and $\mathfrak v=\mathfrak z^\perp$. Since $J_z$ depends only on the projection of $z$ onto $[\mathfrak n,\mathfrak n]$, the constant $\Theta_\mu$ of Gornet and Mast equals $\lambda_*$. Their estimate~\cite[Corollary~2.11]{GornetMast2003} and Lemma~\ref{lem:central-test} applied to a maximizing central direction give
\begin{equation}\label{eq:two-step-radius-equality}
 \frac{2\pi}{\lambda_*}\le\InjRad_g(N)
 \le\ConjRad_g(N)\le\frac{2\pi}{\lambda_*}.
\end{equation}
By duality, and since $J_zu\perp u$ for every $u$, we have
\begin{equation}\label{eq:central-bracket-maximum}
 \lambda_*=\max_{\substack{z\in\mathfrak z,\ |z|=1\\ u,v\in\mathfrak v\ \mathrm{orthonormal}}}
 |\langle J_zu,v\rangle|
 =\max_{\substack{u,v\in\mathfrak v\\ \mathrm{orthonormal}}}|[u,v]|.
\end{equation}
Since $[u,v]$ depends only on the $\mathfrak v$-components, this also equals the maximum of $|[u,v]|$ over all orthonormal pairs in $\mathfrak n$. Complete a maximizing pair $u,v$ to an orthonormal basis of $\mathfrak n$. The entries $[u,v]$ and $[v,u]$ give $\Lambda^2:=\|\mu\|^2\ge2\lambda_*^2$, so
\begin{equation}\label{eq:two-step-radius-comparison}
 \InjRad_g(N)\sqrt{-\Scal_g}
 =\frac{\pi\Lambda}{\lambda_*}\ge\sqrt2\,\pi.
\end{equation}
Equality holds precisely when every other independent bracket in this basis vanishes. Taking $w=[u,v]/\lambda_*$ gives $[u,v]=(\Lambda/\sqrt2)w$. The span of $u,v,w$ is a Heisenberg ideal with central orthogonal complement. Simple connectivity gives the metric product~\eqref{eq:two-step-lower-rigidity}. Conversely, this product has a single nonzero independent bracket in an adapted orthonormal basis and attains equality.
\end{proof}

\subsection{Sectional curvature and rigidity}
The upper curvature bound below has the same equality model as the lower radius bound in Corollary~\ref{cor:two-step-sharp-injectivity}.
\begin{proposition}\label{prop:two-step-curvature-rigidity}
Let $(N^n,g)$ be a connected nonabelian two-step nilpotent metric Lie group. Put $\Lambda=\|\mu\|$. For every two-plane $\sigma$,
\begin{equation}\label{eq:two-step-curvature}
 -\frac38\Lambda^2\le K_g(\sigma)\le\frac18\Lambda^2.
\end{equation}
Both bounds are sharp, and $K_{\max}=\Lambda^2/8$ if and only if $\mathfrak n$ has an orthonormal basis in which the only nonzero basic bracket, apart from skew-symmetry, is
\begin{equation}\label{eq:rank-one-bracket-model}
 [u,v]=\frac{\Lambda}{\sqrt2}\,w.
\end{equation}
Thus $\mathfrak n$ splits orthogonally as a Heisenberg ideal of dimension three and a central ideal.
\end{proposition}
\begin{proof}
Write $\mathfrak n=\mathfrak v\oplus\mathfrak z$, with $\mathfrak z=Z(\mathfrak n)$ and $\mathfrak v=\mathfrak z^\perp$. Adding a Euclidean factor if necessary ensures $\dim\mathfrak z\ge2$ without changing $\Lambda$ or the curvature of the given plane. Diagonalizing the Gram matrix of the horizontal components yields an orthonormal basis of the plane of the form
\begin{equation}\label{eq:two-step-plane-decomposition}
 X=ae_1+cz_1,\qquad Y=be_2+dz_2,\qquad
 a^2+c^2=b^2+d^2=1,
\end{equation}
where $a,b,c,d\ge0$, and $e_1,e_2\in\mathfrak v$ and $z_1,z_2\in\mathfrak z$ are orthonormal pairs. If a component vanishes, choose the corresponding vector by orthonormal completion. Extend these pairs to orthonormal bases and put
\begin{equation}\label{eq:two-step-structure-norm}
 C_{ij}^{\alpha}=\langle[e_i,e_j],z_\alpha\rangle,\qquad
 Q:=\sum_{\alpha}\sum_{i<j}(C_{ij}^{\alpha})^2=\frac{\Lambda^2}{2}.
\end{equation}
Two-step nilpotency eliminates the nested bracket terms in~\eqref{eq:sectional-refined}, giving
\begin{equation}\label{eq:two-step-sectional-components}
\begin{aligned}
 K_g(X\wedge Y)
 &=\frac14b^2c^2(C_{12}^{1})^2
   +\frac14a^2d^2(C_{12}^{2})^2
   -\frac34a^2b^2\sum_\alpha(C_{12}^{\alpha})^2\\
 &\quad+\sum_{r\ge3}\left\{
 \frac14(adC_{1r}^{2}+bcC_{2r}^{1})^2
 -abcd\,C_{1r}^{1}C_{2r}^{2}\right\}.
\end{aligned}
\end{equation}
Set
\begin{equation}\label{eq:two-step-mixing-parameters}
 h:=a^2d^2+b^2c^2\le1.
\end{equation}
Cauchy's inequality and $2abcd\le h$ give, for any $\xi,\zeta\in\mathbb R$,
\begin{equation}\label{eq:two-step-coefficient-bounds}
 \frac14(ad\,\xi+bc\,\zeta)^2\le\frac h4(\xi^2+\zeta^2),\qquad
 |abcd\,\xi\zeta|\le\frac h4(\xi^2+\zeta^2).
\end{equation}
The coefficients of the squared structure constants in the first line of~\eqref{eq:two-step-sectional-components} lie between $-3/4$ and $h/4$. The four constants for each $r$ in the second line are mutually distinct and disjoint from the first line. Applying~\eqref{eq:two-step-coefficient-bounds} and summing over these disjoint groups gives
\begin{equation}\label{eq:two-step-plane-mixing-bound}
 -\frac34Q\le K_g(X\wedge Y)\le\frac h4Q\le\frac Q4.
\end{equation}
Together with~\eqref{eq:two-step-structure-norm}, this proves~\eqref{eq:two-step-curvature}. For the standard Heisenberg metric $[e_1,e_2]=z$, we have $\Lambda^2=2$, and the horizontal and mixed sectional curvatures are $-3/4$ and $1/4$, respectively. Both bounds are therefore attained. Left translations extend the estimates to every point.

Suppose now that $K_{\max}=\Lambda^2/8=Q/4$. Choose a maximizing plane, which exists by compactness of the Grassmannian, and use the preceding decomposition and notation. Estimate~\eqref{eq:two-step-plane-mixing-bound} forces $h=1$. Since
\begin{equation}\label{eq:two-step-mixing-defect}
 1-h=a^2b^2+c^2d^2,
\end{equation}
the constraints in~\eqref{eq:two-step-plane-decomposition} give $a=d=1$ and $b=c=0$, after exchanging $X,Y$ if necessary. Thus $X=e_1$ and $Y=z_2$. In particular, $z_2=Y$ belongs to the original Lie algebra, even if a Euclidean factor was added to complete the basis. Formula~\eqref{eq:two-step-sectional-components} now gives
\begin{equation}\label{eq:two-step-maximizing-mixed-plane}
 \frac Q4=K_g(e_1\wedge z_2)
 =\frac14\sum_{r\ge2}(C_{1r}^{2})^2.
\end{equation}
Comparing with~\eqref{eq:two-step-structure-norm} shows that every structure constant other than $C_{1r}^{2}$ vanishes. Set
\begin{equation}\label{eq:two-step-rigid-frame}
 u=e_1,\qquad w=z_2,\qquad
 v=Q^{-1/2}\sum_{r\ge2}C_{1r}^{2}e_r.
\end{equation}
By~\eqref{eq:two-step-maximizing-mixed-plane}, these vectors are orthonormal and satisfy $[u,v]=\sqrt Q\,w$. The remaining coefficients give $[u,x]=\sqrt Q\langle v,x\rangle w$ for all $x$, while $[x,y]=0$ for $x,y\perp u$. Thus the orthogonal complement of $\operatorname{span}\{u,v,w\}$ is central, proving the bracket model~\eqref{eq:rank-one-bracket-model} and the asserted splitting.

Conversely,~\eqref{eq:rank-one-bracket-model} gives $K_g(u\wedge w)=\Lambda^2/8$. The upper bound in~\eqref{eq:two-step-curvature} then implies $K_{\max}=\Lambda^2/8$.
\end{proof}

\appendix
\section{A compactness argument for the conjugate radius}\label{sec:qualitative-appendix}
O'Sullivan's existence theorem~\cite[Corollary~2]{OSullivan} and compactness give a uniform bound in each fixed dimension, but the argument yields no explicit constant.
\begin{theorem}\label{thm:qualitative-conjugate-bound}
For each $n\ge3$, there is a finite constant $C_n>0$ such that every connected nonabelian $n$-dimensional nilpotent Lie group with a left-invariant Riemannian metric satisfies
\begin{equation}\label{eq:qualitative-conjugate-bound}
 \ConjRad_g(N)\sqrt{-\Scal_g}\le C_n.
\end{equation}
\end{theorem}
\begin{proof}
Work on a fixed Euclidean space $\mathbb R^n$. The Jacobi identity and the vanishing of all nested brackets of length $n$ are polynomial conditions on the structure constants. Thus the set of nilpotent Lie brackets with $\|\mu\|=1$ is a closed subset of a finite-dimensional unit sphere and is compact. Every bracket in this set is nonabelian.

Suppose the conjugate radii are unbounded on this set. Passing to a subsequence, choose $\mu_k\to\mu_\infty$ with $\|\mu_k\|=\|\mu_\infty\|=1$ and $\ConjRad_{g_k}(N_k)\to\infty$, where $(N_k,g_k)$ are the corresponding simply connected metric Lie groups. In Lie exponential coordinates, write $\phi_k=\exp_k^{\mathrm{Lie}}$ and $h_k=\phi_k^*g_k$. Then
\begin{equation}\label{eq:bracket-smooth-convergence}
 h_k\longrightarrow h_\infty
 \quad\text{in }C^\infty\text{ on compact subsets of }\mathbb R^n.
\end{equation}
Indeed, the left-trivialized differential of $\phi_k$ at $X$ is the finite sum $\sum_{j=0}^{n-1}(-1)^j(\ad_X^{\mu_k})^j/(j+1)!$ by nilpotency. The coefficients of $h_k$ are therefore polynomial in $X$ and the structure constants of $\mu_k$ (see also~\cite[Corollary~6.10]{Lauret2012Convergence}).

O'Sullivan's theorem gives a conjugate time $t_0$ along a unit-speed geodesic $\gamma_\infty$ starting at the identity in the limit group. Fix $T>t_0$. By the Morse index theorem, there is a continuous, piecewise smooth normal field $V_\infty$ along $\gamma_\infty|_{[0,T]}$, vanishing at both endpoints, with $I_\infty(V_\infty,V_\infty)<0$.

In these coordinates, let $\gamma_k$ have the same initial data as $\gamma_\infty$. Completeness gives existence on $[0,T]$, and the fixed inner product $(h_k)_0$ gives unit speed. Smooth dependence of the geodesic and parallel-transport equations on a compact neighborhood of the limit trajectory gives convergence of $\gamma_k$ and parallel orthonormal normal frames $E_{k,j}$ with common initial vectors.

Write $V_\infty=\sum_j\xi_jE_{\infty,j}$ and define
\begin{equation}\label{eq:convergent-test-fields}
 V_k=\sum_{j=1}^{n-1}\xi_jE_{k,j}.
\end{equation}
The fields $V_k$ are normal and vanish at both endpoints because the frames $E_{k,j}$ are normal and the coefficients $\xi_j$ vanish at $0$ and $T$. Set $\mathcal R_{k,j\ell}=\langle R^{h_k}(E_{k,j},\dot\gamma_k)\dot\gamma_k,E_{k,\ell}\rangle_{h_k}$. These curvature coefficients converge uniformly on $[0,T]$, so
\begin{equation}\label{eq:index-form-convergence}
\begin{aligned}
 I_k(V_k,V_k)
 &=\int_0^T\left(\sum_j|\xi_j'|^2
   -\sum_{j,\ell}\xi_j\xi_\ell\mathcal R_{k,j\ell}\right)\,dt\\
 &\longrightarrow I_\infty(V_\infty,V_\infty)<0.
\end{aligned}
\end{equation}
Theorem~\ref{thm:negative-index-criterion} gives $\ConjRad_{g_k}(N_k)<T$ for large $k$, a contradiction. For $\|\mu\|=1$, we have $\sqrt{-\Scal_g}=1/2$, so the uniform bound for the conjugate radius gives~\eqref{eq:qualitative-conjugate-bound} for the normalized brackets. The product in~\eqref{eq:qualitative-conjugate-bound} is invariant under rescaling and passage to the universal Riemannian cover.
\end{proof}

\end{document}